\PassOptionsToPackage{dvipsnames,svgnames,table}{xcolor}

\documentclass[11pt]{amsart}  

\usepackage[vmargin=1in, hmargin=1.3in]{geometry}  
\usepackage[font=small,format=plain,labelfont=bf,up,textfont=it,up]{caption}
\usepackage{microtype}                  		
\usepackage{graphicx}						
\usepackage{amssymb}
\usepackage{amsmath}
\usepackage{amsthm}
\usepackage{xcolor}
\usepackage{wasysym}
\usepackage{array}
\usepackage{pst-node}
\usepackage{tikz-cd}
\usepackage{tikz}
\usepackage{tikz-qtree}
\usepackage{mathtools}
\usepackage{amsfonts}
\usepackage{bbm}
\usepackage{listings}
\usepackage{MnSymbol}
\usepackage{multirow}
\usepackage{centernot}
\usepackage{ stmaryrd }
\usepackage{subcaption}
\usepackage[backref=page, bookmarks, bookmarksdepth=2, colorlinks=true, linkcolor=blue, citecolor=blue, urlcolor=blue]{hyperref}
\usepackage{enumitem}

\usepackage[export]{adjustbox}
\usepackage{verbatim}
\usepackage{makecell}
\usepackage{xfrac}
\usepackage{float}
\usepackage[OT1]{fontenc}

\apptocmd{\thebibliography}{\raggedright}{}{}
\renewcommand*{\backref}[1]{}
\renewcommand*{\backrefalt}[4]{%
    \ifcase #1 (Not cited.)%
    \or        (Cited on page~#2.)%
    \else      (Cited on pages~#2.)%
    \fi}

\theoremstyle{plain}
\newtheorem*{theorem*}{Theorem}
\newtheorem*{conjecture*}{Conjecture}
\newtheorem*{corollary*}{Corollary}
\newtheorem{theorem}{Theorem}[section]
\newtheorem{maintheorem}{Theorem}

\newtheorem{proposition}[theorem]{Proposition}
\newtheorem{lemma}[theorem]{Lemma}

\newtheorem{corollary}[theorem]{Corollary}

\newtheorem{question}[theorem]{Question}

\theoremstyle{definition}

\theoremstyle{remark}

\theoremstyle{remark}
\newtheorem{rmk}[theorem]{Remark}
\newenvironment{remark}[1][]{\begin{rmk}[#1]}{\end{rmk}}
\newtheorem{eg}[theorem]{Example}
\newenvironment{example}[1][]{\begin{eg}[#1]}{\end{eg}}

\definecolor{colorblind_blue}{RGB}{0,114,178}
\definecolor{colorblind_orange}{RGB}{213,94,0}
\definecolor{colorblind_green}{RGB}{0,158,115}
\definecolor{colorblind_purple}{RGB}{204,121,167}
\definecolor{colorblind_darkpurple}{RGB}{126,41,84}

\newcommand{\arxiv}[1]{\href{http://arxiv.org/abs/#1}{{\tt arXiv:#1}}}

\newcommand{\Z}{\mathbb Z}
\newcommand{\Q}{\mathbb Q}

\usepackage{mathrsfs}

\title[Virtual abelianizations of mapping class groups via handlebody groups]{Virtual abelianizations of mapping class groups via handlebody groups}

\author{Annie Holden}
\address{Department of Mathematics, University of Pennsylvania, Philadelphia, PA, USA}
\email{holdena@sas.upenn.edu}

\begin{document}

\newpage

\begin{abstract}
We prove that the first rational homology of every
finite-index subgroup of the mapping class group of
a surface of genus at least two is generated by
classes of elements that extend over some
handlebody. As a consequence, we reduce Ivanov's
question on the virtual first Betti number of
mapping class groups to the analogous question for
handlebody groups. Combining our result with
Kazhdan's property (T) for automorphism groups of
free groups, we further show that, for closed
surfaces of genus at least four, the generators
can be chosen to extend over a handlebody and
induce the trivial outer automorphism of its
fundamental group.
\end{abstract}

\maketitle
\thispagestyle{empty}

\section{Introduction}

Let $\Sigma_{g,p}^b$ be an oriented surface of genus $g$
with $p$ marked points and $b$ boundary components. We omit $p$ and $b$ when they vanish. The mapping class group $\operatorname{Mod}(\Sigma_{g,p}^b)$ is the group of isotopy classes of orientation-preserving homeomorphisms of $\Sigma_{g,p}^b$ fixing the marked points and boundary components pointwise. Our motivation for this paper is the following well-known question of Ivanov. \begin{question}[Ivanov]
    Let $g \geq 3$ and $p,b \geq 0$. Does there exist a finite-index subgroup $\Gamma < \operatorname{Mod}(\Sigma_{g,p}^b)$ such that $H_1(\Gamma; \Q) \neq 0$?
\end{question} \noindent Ivanov's conjecture asserts that the answer to this question is negative. See \cite{Ivanov} for an overview and see Problem 2.11 (A) in Kirby’s list \cite{Kirby}. 

The restriction to $g \geq 3$ is necessary. The group
$\operatorname{Mod}(\Sigma_1) \cong \operatorname{SL}_2(\Z)$ is virtually free, and
McCarthy and Taherkhani \cite{McCarthy,Taherkhani}
independently showed that
$\operatorname{Mod}(\Sigma_2)$ admits a finite-index
subgroup with infinite abelianization. Recently, Fu \cite[Corollary 1.2]{Fu} constructed a counterexample to Ivanov's conjecture in genus
three with one marked point. Ivanov's question remains open for closed surfaces of genus three.

Several sufficient conditions for finite-index
subgroups of mapping class groups to have finite
abelianization are known. Hain and McCarthy \cite{Hain,McCarthy} showed that finite-index subgroups containing the Torelli group
have finite abelianization. Putman \cite{Putman}
extended this result to finite-index subgroups
containing the Johnson kernel. More recently,
Ershov--He \cite{ErshovHe} proved that, for each
$k \geq 1$ and $g$ sufficiently large relative to
$k$, every finite-index subgroup of
$\operatorname{Mod}(\Sigma_g)$ containing the
$k$th term of the Johnson filtration has finite
abelianization.

The analogous question for $\operatorname{Aut}(F_n)$, the
automorphism group of a free group of rank $n$, has been
answered negatively for $n \geq 4$ by the work of
Kaluba--Nowak--Ozawa, Kaluba--Kielak--Nowak, and Nitsche
\cite{PropertyT5,PropertyT6,Nitsche}, who
established that these groups have Kazhdan's property (T).
In this paper, we show how handlebody groups allow
us to relate these two problems. Our main result is
that, for $g \geq 2$ and any finite-index subgroup
$\Gamma < \operatorname{Mod}(\Sigma_{g,p}^b)$,
the group $H_1(\Gamma;\Q)$ is generated by classes of elements of $\Gamma$ that extend over some handlebody.
Combining this result with property (T) for automorphism
groups of free groups, we further reduce Ivanov's
question for closed surfaces of genus $g \geq 4$
to the study of twist groups of handlebodies.

\subsection{Main results} Let $\mathcal{V}_{g,p}^b$ be a handlebody of genus $g$ with $p$ marked points and $b$ distinguished disks in its boundary. By abuse of notation, we write $\partial\mathcal{V}_{g,p}^b = \Sigma_{g,p}^b$, where we remove the interiors of the distinguished disks.

Each identification of $\Sigma_{g,p}^b$ with the
boundary of such a handlebody determines a subgroup
of $\operatorname{Mod}(\Sigma_{g,p}^b)$ consisting
of mapping classes that extend over the handlebody.
Let $\mathscr{H}_{g,p}^b$ denote the collection of
all such subgroups. These subgroups form a single
conjugacy class in $\operatorname{Mod}(\Sigma_{g,p}^b)$,
and we denote their common isomorphism type by
$\mathcal{H}_{g,p}^b$, which we call the
\emph{handlebody group}. When $p=b=0$, we write
$\mathscr{H}$ for this collection.
See \cite{Hensel} for a comprehensive overview
of handlebody groups.

For each finite-index subgroup
$\Gamma < \operatorname{Mod}(\Sigma_{g,p}^b)$ and
$\mathcal{H} \in \mathscr{H}_{g,p}^b$, the inclusion
$\Gamma \cap \mathcal{H} \hookrightarrow \Gamma$ induces
a homomorphism
$$H_1(\Gamma \cap \mathcal{H};\Q)
\longrightarrow H_1(\Gamma;\Q).$$
Taking the sum of these induced homomorphisms, we obtain
the natural map
$$\eta_\Gamma:
\bigoplus_{\mathcal{H} \in \mathscr{H}_{g,p}^b}
H_1(\Gamma \cap \mathcal{H};\Q)
\longrightarrow H_1(\Gamma;\Q).$$ Our main result is the following.

\begin{maintheorem} \label{maintheorem:surjectivemarked}
    Let $g \geq 2$ and $p,b \geq 0$, and let
    $\Gamma < \operatorname{Mod}(\Sigma_{g,p}^b)$
    be a finite-index subgroup. Then the natural map
    $\eta_\Gamma$ is surjective.
\end{maintheorem}

\begin{remark}
    Theorem \ref{maintheorem:surjectivemarked}
    applies in genus two and three, where finite-index
    subgroups with nontrivial rational abelianization
    are known to exist. In particular, the target
    of $\eta_\Gamma$ can be nontrivial whenever $g=2$, or when $g=3$ and $p+b \geq 1$.
\end{remark}

Theorem \ref{maintheorem:surjectivemarked} says
that $H_1(\Gamma;\Q)$ is generated by the classes
of elements of $\Gamma$ that extend over some
handlebody. We emphasize that our result applies
to arbitrary finite-index subgroups $\Gamma$.
In particular, we do not assume that $\Gamma$
contains any term of the Johnson filtration.

\subsection{Implications for Ivanov's question}

Hensel \cite[Question 8.7]{Hensel} asked the handlebody analogue of Ivanov's question for $g \geq 4$ and $p=b=0$. We consider the following generalization. \begin{question} \label{question:hensel} 
    Let $g \geq 4$ and $p,b \geq 0$. Does there exist a finite-index subgroup $\Delta < \mathcal{H}_{g,p}^b$ such that $H_1(\Delta; \Q) \neq 0$?
\end{question} 

Since the handlebody groups in $\mathscr{H}_{g,p}^b$ form
a single conjugacy class and $\Gamma \cap \mathcal{H}$
is finite-index in $\mathcal{H}$ whenever $\Gamma$
is finite-index in $\operatorname{Mod}(\Sigma_{g,p}^b)$,
we obtain the following immediate consequence of
Theorem \ref{maintheorem:surjectivemarked}.

\begin{corollary} \label{corollary:ivanov}
    Fix $g \geq 4$ and $p,b \geq 0$. If every finite-index subgroup of $\mathcal{H}_{g,p}^b$ has finite abelianization, then every finite-index subgroup of
    $\operatorname{Mod}(\Sigma_{g,p}^b)$ has finite abelianization.
\end{corollary}

Thus, a negative answer to Question
\ref{question:hensel} gives a negative answer to
Ivanov's question for surfaces of the same genus
and with the same decorations.

\begin{remark}
    We restrict to $g \geq 4$ in Corollary
    \ref{corollary:ivanov} because
    $\operatorname{Out}(F_3)$ admits a finite-index subgroup
    with infinite abelianization \cite{GrunewaldLubotzky,McCool,Bogopolski}, and hence so does $\mathcal{H}_3$. In particular, Corollary \ref{corollary:ivanov} cannot be used to resolve Ivanov's question for closed surfaces
    of genus three. \end{remark}

\subsection{Implications for the Putman--Wieland Conjecture} The extension of our main theorem to surfaces with
marked points and boundary components is particularly
relevant to the Putman--Wieland conjecture \cite{PutmanWieland}, which predicts that certain mapping class group actions on the homology of finite covers of surfaces have no nonzero finite
orbits. Originally motivated by Ivanov's question, the Putman--Wieland conjecture has since attracted considerable attention, with connections to algebraic geometry, Hodge theory, and the representation theory of surface groups. See, for instance, \cite{MarkovicTosic,LandesmanLittCanonical, LandesmanLittSawin} and the survey \cite{LandesmanLittIntroduction}. The Putman--Wieland conjecture was disproved in genus two by Markovi\'c \cite{Markovic} and,
more recently, in genus three by Fu \cite{Fu}.

Combining Corollary \ref{corollary:ivanov} with
\cite[Theorems A and C and the remark following
Theorem C]{PutmanWieland}, we obtain the following consequence. 

\begin{corollary} \label{corollary:putmanwieland} Suppose that, for some fixed $g \geq 4$ and all $p,b \geq 0$, every finite-index subgroup of $\mathcal{H}_{g,p}^b$ has finite abelianization. Then both Ivanov's conjecture and the Putman--Wieland conjecture hold in every genus at least $g$.
\end{corollary} 

\subsection{Reduction to twist groups} One advantage of working with handlebody groups is their
relationship with automorphism groups of free groups.
In particular, the action of $\mathcal{H}_g$ on the
fundamental group of the handlebody gives rise to a
short exact sequence
$$1 \longrightarrow \mathcal{T}_g
\longrightarrow \mathcal{H}_g
\xlongrightarrow{\rho} \operatorname{Out}(F_g)
\longrightarrow 1,$$
where the twist group $\mathcal{T}_g$ is the subgroup
of $\mathcal{H}_g$ generated by Dehn twists about
meridians. See \cite{Griffiths,Luft}.

Let $g \geq 4$ and let $\Delta < \mathcal{H}_g$
be a finite-index subgroup. Since
$\operatorname{Out}(F_g)$ has Kazhdan's property (T),
so does its finite-index subgroup $\rho(\Delta)$, by \cite[Theorem 1.7.1]{BdlHV}. In particular, $H_1(\rho(\Delta);\Q)=0$. Thus, the five-term exact sequence associated to $$1 \longrightarrow \Delta \cap \mathcal{T}_g
\longrightarrow \Delta
\longrightarrow \rho(\Delta)
\longrightarrow 1$$
gives a surjection
$$H_1(\Delta \cap \mathcal{T}_g;\Q)
\longrightarrow H_1(\Delta;\Q).$$
See also the proof of \cite[Theorem B]{HoldenAbelianizations}.

Thus, to answer Hensel's original question, it suffices to
understand the contribution of the twist group to
the abelianizations of finite-index subgroups of
$\mathcal{H}_g$. In \cite[Theorem A]{HoldenAbelianizations}, the
author showed that, for $g \geq 4$, meridian multitwists
in $\Delta$ vanish in $H_1(\Delta;\Q)$. In particular,
$H_1(\Delta;\Q)=0$ whenever $\Delta \cap \mathcal{T}_g$ is generated by meridian multitwists.

Combining the above surjection with Theorem
\ref{maintheorem:surjectivemarked} allows us to further
reduce Ivanov's question for closed surfaces to the
study of twist groups. For each $\mathcal{H} \in \mathscr{H}$, we denote by
$\mathcal{T}(\mathcal{H})$ its associated twist group.

\begin{corollary} \label{corollary:twistgroups}
    Let $g \geq 4$ and let
    $\Gamma < \operatorname{Mod}(\Sigma_g)$
    be a finite-index subgroup. Then the natural map
    $$\bigoplus_{\mathcal{H} \in \mathscr{H}}
    H_1(\Gamma \cap \mathcal{T}(\mathcal{H});\Q)
    \longrightarrow H_1(\Gamma;\Q)$$
    is surjective.
\end{corollary}

Thus, for $g \geq 4$, the rational abelianization of a
finite-index subgroup $\Gamma < \operatorname{Mod}(\Sigma_g)$
is generated by classes of elements of $\Gamma$ that extend
over some handlebody and induce the trivial outer
automorphism of its fundamental group.

Although $\mathcal{T}(\mathcal{H})$ is generated by
meridian twists, its finite-index subgroups need not
a priori be generated by powers of meridian twists.
Understanding the contribution of these subgroups
to $H_1(\Gamma;\Q)$ is thus a natural next step
towards answering Ivanov's question.

\subsection{Outline of the proof}

Let $C(\Gamma)$ denote the cokernel of $\eta_\Gamma$.
Our goal is to show that $C(\Gamma)=0$ for every
finite-index subgroup
$\Gamma < \operatorname{Mod}(\Sigma_{g,p}^b)$.
In Section \ref{section:reducetoclosed} and
Lemma \ref{lemma:normal}, we show that it suffices
to consider $C(\Gamma)$ for finite-index normal subgroups of the closed mapping class group $\operatorname{Mod}(\Sigma_g)$.

In Section \ref{section:spanningset}, we adapt work of
Boggi and an argument of Putman--Wieland to show
that $H_1(\Gamma;\Q)$ is spanned by classes of
mapping classes supported on subsurfaces of genus
at most one. By studying which mapping classes
extend over handlebodies (and thus vanish in $C(\Gamma)$), we further show that
$C(\Gamma)$ is spanned by classes of mapping classes
supported on one-holed tori.

For each one-holed torus $S \subseteq \Sigma_g$,
let $G_S$ denote the image of $\operatorname{Mod}(S)$
in $\operatorname{Mod}(\Sigma_g)$ under the homomorphism
induced by inclusion, and let
$$W(G_S,\Gamma) :=
\operatorname{im}(H_1(\Gamma \cap G_S;\Q)
\longrightarrow C(\Gamma)).$$
Our spanning set thus gives
$$C(\Gamma) = \sum_{S} W(G_S,\Gamma),$$
where the sum is over all one-holed tori in $\Sigma_g$.

In Section \ref{section:actionsoncokernel}, we study
the conjugation action of $G_S$ on $W(G_S,\Gamma)$
and show that triviality of this action implies
that $W(G_S,\Gamma)=0$. Our main geometric argument
uses an interval bundle construction to show that
$W(G_S,\Gamma)$ is spanned by classes of mapping
classes supported on a one-holed torus disjoint
from $S$. Since such mapping classes commute with
every element of $G_S$, the conjugation action is
trivial. It follows that $W(G_S,\Gamma)=0$ for
every $S$, completing the proof.

\subsection{Acknowledgments} I thank Nir Gadish for many conversations about using handlebody groups to study mapping class groups, and Filippo Bianchi for introducing me to Question \ref{question:hensel}. I also thank Gargi Biswas for ongoing discussions about property (T), which have kept me thinking about Ivanov's question and related problems.

\subsection{AI usage} During preparation, the author used ChatGPT to brainstorm potential ways to apply her results in \cite{HoldenAbelianizations} to Ivanov's question and to search literature. Its main contribution was pointing the author to the proof of \cite[Lemma 3.2]{PutmanWieland}, whose ideas were key to the proofs in Sections \ref{section:spanningset} and \ref{section:actionsoncokernel}. ChatGPT was also used to proofread.

\section{Reduction to the closed case} \label{section:reducetoclosed}

For the rest of this paper, we work with the cokernel $$C(\Gamma) := H_1(\Gamma; \Q) / \operatorname{im}(\eta_{\Gamma}).$$ For $f \in \Gamma$, we denote its class in $H_1(\Gamma;\Q)$ and its image in $C(\Gamma)$ by $[f]$, with the meaning clear from context. To prove Theorem \ref{maintheorem:surjectivemarked}, it suffices to show $C(\Gamma) = 0$ for all finite-index subgroups $\Gamma < \operatorname{Mod}(\Sigma_{g,p}^b)$. 

In this section, we reduce to the case where $p=b=0$. Consider the surjective homomorphism
$$\tilde{\pi}: \operatorname{Mod}(\Sigma_{g,p}^b)
\longrightarrow \operatorname{Mod}(\Sigma_g)$$
obtained by capping off the boundary components and
forgetting the marked points. We have the following proposition.

\begin{proposition} \label{prop:forgetfulcokernel}
    Let $\Gamma < \operatorname{Mod}(\Sigma_{g,p}^b)$
    be a finite-index subgroup, and let
    $\overline{\Gamma} := \tilde{\pi}(\Gamma)$. Then $\tilde{\pi}$
    induces an isomorphism $C(\Gamma) \cong C(\overline{\Gamma}).$
\end{proposition} Since $\overline{\Gamma}$ is a finite-index subgroup of $\operatorname{Mod}(\Sigma_g)$, Proposition \ref{prop:forgetfulcokernel} implies that it suffices to prove Theorem \ref{maintheorem:surjectivemarked} in the closed case. 

\begin{remark}
    Proposition \ref{prop:forgetfulcokernel} implies that $\eta_\Gamma$ is surjective if and only if $\eta_{\overline{\Gamma}}$ is surjective. We emphasize that this does not imply that $H_1(\Gamma;\Q)=0$ whenever $H_1(\overline{\Gamma};\Q)=0$.
\end{remark}

To prove Proposition \ref{prop:forgetfulcokernel}, we first describe the relationship between the
handlebody subgroups of $\operatorname{Mod}(\Sigma_{g,p}^b)$ and those of $\operatorname{Mod}(\Sigma_g)$.

\begin{lemma} \label{lemma:handlebodypreimage}
    Fix $g \geq 2$ and $p,b \geq 0$.
    The decorated handlebody groups are precisely
    the preimages of the closed handlebody groups
    under the forgetful homomorphism $\tilde{\pi}$.
    In particular,
    $$\mathscr{H}_{g,p}^b =
    \{ \tilde{\pi}^{-1}(\mathcal{H}) \; | \;
    \mathcal{H} \in \mathscr{H} \}.$$
\end{lemma}

\begin{proof}
    Fix a handlebody filling $\mathcal{V}_{g,p}^b$
    of $\Sigma_{g,p}^b$ with associated handlebody
    group $\mathcal{H}_{g,p}^b \in \mathscr{H}_{g,p}^b$.
    Let $\mathcal{V}_g$ be the handlebody obtained
    by forgetting the decorations, and let
    $\mathcal{H} \in \mathscr{H}$ be its associated
    handlebody group. Clearly, every element of $\mathcal{H}_{g,p}^b$ belongs to $\tilde{\pi}^{-1}(\mathcal{H})$.

For the reverse inclusion, we adapt the argument of Hensel \cite[Section 3]{Hensel}, who establishes the result when $p+b=1$. Let $f \in \tilde{\pi}^{-1}(\mathcal{H})$.
From this, we know the following.
\begin{itemize}
    \item Since $f \in \operatorname{Mod}(\Sigma_{g,p}^b)$,
    extending a representative of $f$ by the identity over the distinguished disks gives a homeomorphism
    $F: \Sigma_g \longrightarrow \Sigma_g$ that fixes
    the decorations pointwise. We do not yet know
    whether $F$ extends over $\mathcal{V}_g$.

    \item Since $\tilde{\pi}(f) \in \mathcal{H}$,
    it has a representative homeomorphism
    $H: \Sigma_g \longrightarrow \Sigma_g$ that
    extends over $\mathcal{V}_g$. This
    homeomorphism need not fix the decorations.
\end{itemize}
We claim that $F$ extends over $\mathcal{V}_g$, and the desired result that $f \in \mathcal{H}_{g,p}^b$ will follow. Since $H$ and $F$ both represent $\tilde{\pi}(f)$ in
$\operatorname{Mod}(\Sigma_g)$, they are isotopic.
The key observation in the proof of
\cite[Lemma 3.3]{Hensel} is that this isotopy extends
over the handlebody. Let $H'$ be a homeomorphism of our handlebody that restricts to $H$ on its boundary. Then we may isotope $H'$ to a homeomorphism $F'$ of the handlebody whose restriction to the boundary is exactly $F$. Since $F$ fixes the decorations pointwise, so does $F'$. Hence
$f \in \mathcal{H}_{g,p}^b$.
    
Varying the handlebody filling gives the desired equality. \end{proof}

In particular, Lemma \ref{lemma:handlebodypreimage}
implies that $\ker(\tilde{\pi})$ is contained in every handlebody
subgroup of $\operatorname{Mod}(\Sigma_{g,p}^b)$.
We are now ready to prove Proposition \ref{prop:forgetfulcokernel}.

\begin{proof}[Proof of Proposition \ref{prop:forgetfulcokernel}]
    Our goal is to show \begin{equation} \label{eq:3IM} C(\Gamma) = \frac{H_1(\Gamma; \Q)}{\operatorname{im}(\eta_{\Gamma})} \cong \frac{H_1(\overline{\Gamma}; \Q)}{\operatorname{im}(\eta_{\overline{\Gamma}})} = C(\overline{\Gamma}). \end{equation} We denote by $\pi: \Gamma \longrightarrow \overline{\Gamma}$ the restriction $\tilde{\pi}|_{\Gamma}$. Since $\pi$ is surjective, the induced map \begin{equation}
        \pi_*: H_1(\Gamma; \Q) \longrightarrow H_1(\overline{\Gamma}; \Q)
    \end{equation} is also surjective. It follows that \begin{equation} \label{eq:forgetfulnumerator} H_1(\Gamma; \Q) / \operatorname{ker}(\pi_*) \cong H_1(\overline{\Gamma}; \Q). \end{equation} In order to apply the third isomorphism theorem to obtain the desired isomorphism (Equation \ref{eq:3IM}), it remains to establish the following two facts:
     \begin{enumerate}
        \item $\operatorname{ker}(\pi_*) \subseteq \operatorname{im}(\eta_{\Gamma})$.
        \item The restriction of $\pi_*$ induces an isomorphism $$\operatorname{im}(\eta_{\Gamma}) / \operatorname{ker}(\pi_*) \cong \operatorname{im}(\eta_{\overline{\Gamma}}).$$
    \end{enumerate} 
    
    First, we show $\operatorname{ker}(\pi_*) \subseteq \operatorname{im}(\eta_{\Gamma})$. Let $K := \operatorname{ker}(\pi) = \Gamma \cap \operatorname{ker}(\tilde{\pi})$. The five-term exact sequence of $$1 \longrightarrow K \longrightarrow \Gamma \longrightarrow \overline{\Gamma} \longrightarrow 1$$ contains the exact sequence $$H_1(K; \Q)_{\Gamma} \xlongrightarrow{\iota_*} H_1(\Gamma; \Q) \xlongrightarrow{\pi_*} H_1(\overline{\Gamma}; \Q) \longrightarrow 0.$$  By exactness, $\operatorname{ker}(\pi_*) = \operatorname{im}(\iota_*)$.
Moreover, since the natural map
$H_1(K;\Q) \longrightarrow H_1(K;\Q)_{\Gamma}$
is surjective, $\operatorname{im}(\iota_*)$ is precisely
the image of the map $H_1(K;\Q) \longrightarrow H_1(\Gamma;\Q)$
induced by inclusion. By Lemma \ref{lemma:handlebodypreimage}, the group $K$ is contained in $\Gamma \cap \mathcal{H}$ for every
decorated handlebody group $\mathcal{H}$. Thus, the above
map factors through $H_1(\Gamma \cap \mathcal{H};\Q)$,
and we obtain
\begin{equation} \label{eq:kernelsubsetimage}
    \operatorname{ker}(\pi_*) \subseteq
    \operatorname{im}(\eta_{\Gamma})
\end{equation}
as desired.

Second, we show that the restriction of $\pi_*$ induces an isomorphism
    \begin{equation} \label{eq:forgetfuldenominator} \operatorname{im}(\eta_\Gamma)/\ker(\pi_*) \cong \operatorname{im}(\eta_{\overline{\Gamma}}). \end{equation} By Equation \eqref{eq:kernelsubsetimage}, the kernel of the restriction $\pi_* |_{\operatorname{im}(\eta_{\Gamma})}$ is precisely $\operatorname{ker}(\pi_*)$, and so $$\operatorname{im}(\eta_{\Gamma}) / \operatorname{ker}(\pi_*) \cong \pi_*(\operatorname{im}(\eta_{\Gamma})).$$ It remains to show that \begin{equation}
        \label{eq:pistar=image} \pi_*(\operatorname{im}(\eta_{\Gamma})) = \operatorname{im}(\eta_{\overline{\Gamma}}).
    \end{equation} For every closed handlebody group $\mathcal{H}$, we have $$\pi( \Gamma \cap \tilde{\pi}^{-1}(\mathcal{H})) = \overline{\Gamma} \cap \mathcal{H}.$$ It follows that the induced homomorphism $$H_1(\Gamma \cap \tilde{\pi}^{-1}(\mathcal{H}); \Q) \longrightarrow H_1(\overline{\Gamma} \cap \mathcal{H}; \Q)$$ is surjective. Since every marked handlebody group is of the form $\tilde{\pi}^{-1}(\mathcal{H})$, summing over all decorated handlebodies gives Equation \eqref{eq:pistar=image}, and so establishes Equation \eqref{eq:forgetfuldenominator}.  
    
    We are now ready to apply the third isomorphism
    theorem. By Equation \eqref{eq:kernelsubsetimage},
    we have
    \begin{align*}
        C(\Gamma)
        &= \frac{H_1(\Gamma;\Q)}
        {\operatorname{im}(\eta_\Gamma)} \\
        &\cong
        \frac{H_1(\Gamma;\Q)/\ker(\pi_*)}
        {\operatorname{im}(\eta_\Gamma)/\ker(\pi_*)} \\
        &\cong
        \frac{H_1(\overline{\Gamma};\Q)}
        {\operatorname{im}(\eta_{\overline{\Gamma}})} \\
        &= C(\overline{\Gamma}),
    \end{align*}
    where the second isomorphism follows from Equations
    \eqref{eq:forgetfulnumerator} and
    \eqref{eq:forgetfuldenominator}. \end{proof}

Thus, for the remainder of the proof of Theorem \ref{maintheorem:surjectivemarked}, we may assume that $p=b=0$.

\section{A spanning set for the cokernel} \label{section:spanningset}

By Proposition \ref{prop:forgetfulcokernel}, to prove Theorem \ref{maintheorem:surjectivemarked}, it suffices to show $C(\Gamma) = 0$ for all finite-index subgroups $\Gamma < \operatorname{Mod}(\Sigma_g)$. In this section, we construct a spanning set for $C(\Gamma)$. In particular, we prove the following proposition.

\begin{proposition} \label{prop:supportoneholedtorus}
    Let $g \geq 2$ and let $\Gamma < \operatorname{Mod}(\Sigma_g)$ be a finite-index subgroup. Then $$C(\Gamma) = \operatorname{span}_{\Q} \{ [f] \; | \; f \in \Gamma \text{ is supported on a one-holed torus} \}.$$
\end{proposition} Here, a \emph{one-holed torus} is a genus-one surface with one boundary component, homeomorphic to $\Sigma_1^1$. Before we prove Proposition \ref{prop:supportoneholedtorus}, we introduce three lemmas.

Let $S$ be a compact, connected, oriented surface
of genus at least two. The \emph{curve complex}
$\mathcal{C}(S)$ is the simplicial complex whose
$k$-simplices are sets of $k+1$ distinct isotopy
classes of essential, nonperipheral simple closed
curves on $S$ that can be realized disjointly.
For a subgroup $\Delta < \operatorname{Mod}(S)$
and a vertex $c \in \mathcal{C}(S)^{(0)}$, we denote
the stabilizer of $c$ in $\Delta$ by
$$\Delta_c := \{f \in \Delta \; | \; f(c) = c\}.$$ 

The following lemma is an adaptation of Step 1 of the proof of \cite[Lemma 3.2]{PutmanWieland}.

\begin{lemma} \label{lemma:curvestabilizers}
    Let $S$ be a compact, connected, oriented surface
    of genus at least two, and let
    $\Delta < \operatorname{Mod}(S)$ be a finite-index
    subgroup. Then the natural map
    $$\bigoplus_{c \in \mathcal{C}(S)^{(0)}}
    H_1(\Delta_c;\Q) \longrightarrow H_1(\Delta;\Q)$$
    is surjective.
\end{lemma}

\begin{proof}
Since $S$ has genus at least two, it follows
    from work of Harer and Boggi that
    $\mathcal{C}(S)$ is connected and
    $$H_1(\mathcal{C}(S);\Q)
    = H_1(\mathcal{C}(S)/\Delta;\Q) = 0.$$
    See\footnote{Although the results in \cite{PutmanCurveComplex}
are stated for surfaces with punctures, they apply
in our setting as well. Replacing each
boundary component of $S$ with a puncture preserves
the curve complex, and the action of $\Delta$ on
$\mathcal{C}(S)$ factors through its finite-index
image in the mapping class group of the
punctured surface.} \cite[Section 1.1 and Theorem A]{PutmanCurveComplex}.

By \cite[Theorem 2.4]{PutmanWieland}, if a group $G$
acts without rotations on a connected simplicial
complex $X$ with
$$H_1(X;\Q) = H_1(X/G;\Q) = 0,$$
then $H_1(G;\Q)$ is generated by the images of the
first rational homology groups of the vertex stabilizers. Applying this result to the action of $\Delta$ on
the barycentric subdivision of $\mathcal{C}(S)$,
we see that $H_1(\Delta;\Q)$ is generated by the
images of the first rational homology groups of
multicurve stabilizers.\footnote{Passing to the
barycentric subdivision ensures that $\Delta$ acts
without rotations. The vertices of the barycentric
subdivision correspond to nonempty simplices of
$\mathcal{C}(S)$, and hence to multicurves rather
than just individual curves.} If $f \in \Delta$ stabilizes a multicurve, then
$f$ permutes its components. Thus, there exists
$k \geq 1$ such that $f^k$ stabilizes each component
individually. Since $[f^k]=k[f]$ in $H_1(\Delta;\Q)$,
it follows that the natural map
$$\bigoplus_{c \in \mathcal{C}(S)^{(0)}}
H_1(\Delta_c;\Q) \longrightarrow H_1(\Delta;\Q)$$
is surjective.
\end{proof} We now use Lemma \ref{lemma:curvestabilizers} to prove the following.

\begin{lemma} \label{lemma:supportgenusone}
    Let $S$ be a compact, connected, oriented surface, and let $\Delta < \operatorname{Mod}(S)$ be a finite-index subgroup. We have $$H_1(\Delta;\Q) = \operatorname{span}_{\Q} \{ [f] \; | \; f \in \Delta \text{ is supported on a connected subsurface of genus at most one} \}.$$
\end{lemma}

\begin{proof}
    Our proof is an adaptation of Step 2 of the proof of \cite[Lemma 3.2]{PutmanWieland}. For a surface $S$ of genus $h$ with $b$ boundary components, we define its complexity to be
    $$X(S) := 3h + b - 3.$$ We proceed by induction on $X(S)$. Note that if $S$ has genus at most one, and in particular if $X(S) \leq 2$,
    the desired result is immediate, since every element of $\Delta$ is supported on $S$ itself. Thus, we may assume that $S$ has genus at least two and that the desired result holds for all surfaces of strictly smaller complexity and all finite-index subgroups of
    their mapping class groups.

    By Lemma \ref{lemma:curvestabilizers}, it suffices
to show that, for each $c \in \mathcal{C}(S)^{(0)}$
and $f \in \Delta_c$, the class $[f]$ lies in the
desired span. Fix such a curve $c$ and an element
$f \in \Delta_c$. As above, we may freely replace
$f$ with a positive power. We have two cases.

\textbf{Case 1: $c$ is nonseparating.} Replacing $f$ with $f^2$ if necessary, we may assume
    that $f$ preserves the orientation of $c$ and hence
    is supported on the subsurface $S'$ obtained by
    cutting along $c$.
    Let
    $$\iota: \operatorname{Mod}(S') \longrightarrow
    \operatorname{Mod}(S)$$
    be the homomorphism induced by inclusion, and let
    $\Delta' := \iota^{-1}(\Delta)$. Then $\Delta'$ is a
    finite-index subgroup of $\operatorname{Mod}(S')$
    and $f \in \iota(\Delta')$. Since
$$X(S') = X(S) - 1,$$ the inductive hypothesis implies that
$H_1(\Delta';\Q)$ is spanned by classes of mapping
classes supported on subsurfaces of genus at most
one. Applying $\iota_*$, we see that $[f]$ lies in
the desired span.

\textbf{Case 2: $c$ is separating.} Cutting along $c$ gives subsurfaces $S_1$ and $S_2$.
    Since
    $$X(S_1) + X(S_2) = X(S) - 1$$
    and $X(S_i) \geq 0$ for $i \in \{1,2\}$, we have
    $X(S_i) < X(S)$ for each $i$.

    Replacing $f$ with $f^2$ if necessary, we may assume
    that $f$ preserves each $S_i$. Thus we can write
    $f = f_1 f_2$, where each $f_i$ is supported on $S_i$.
    Let
    $$\iota_i: \operatorname{Mod}(S_i) \longrightarrow
    \operatorname{Mod}(S)$$
    be the homomorphism induced by inclusion, and let
    $\Delta_i := \iota_i^{-1}(\Delta)$.
    Since each $\Delta_i$ is a finite-index subgroup of
    $\operatorname{Mod}(S_i)$, there exists $k \geq 1$
    such that $f_i^k \in \iota_i(\Delta_i)$ for each $i$.
    Since $f_1$ and $f_2$ commute, we have
    $$f^k = (f_1 f_2)^k = f_1^k f_2^k,$$
    and hence
    $$k[f] = [f_1^k] + [f_2^k]$$
    in $H_1(\Delta;\Q)$. By applying the inductive
    hypothesis to each $\Delta_i$, we see that the
    right-hand side is in the desired span. It follows
    that $[f]$ is also in the desired span, completing
    the proof. \end{proof}

In the following lemma, we give a sufficient condition for a mapping class supported on a subsurface to extend over a handlebody.

\begin{lemma} \label{lemma:capping}
    Let $S \subseteq \Sigma_g$ be a connected subsurface,
    and let $\widehat{S}$ be the closed surface obtained
    by capping off each boundary component of $S$.
    Let
    $$\kappa: \operatorname{Mod}(S) \longrightarrow
    \operatorname{Mod}(\widehat{S})$$
    be the capping homomorphism, and let
    $$i: \operatorname{Mod}(S) \longrightarrow
    \operatorname{Mod}(\Sigma_g)$$
    be the homomorphism induced by inclusion. Then there
    exists a handlebody group $\mathcal{H} \in \mathscr{H}$ such that
    $i(\ker(\kappa)) \subseteq \mathcal{H}$.
\end{lemma}

\begin{proof}
    As in the proof of \cite[Lemma 5.7]{Hensel}, we will construct a handlebody filling $\mathcal{V}$ of
$\Sigma_g$ via the following steps. \begin{enumerate}
    \item Cut $\Sigma_g$ along the boundary components of $S$. 
    \item Cap off the boundary components of the resulting surfaces. 
    \item Choose a handlebody filling of each of the surfaces. 
    \item Glue the handlebodies along the corresponding capping disks.
\end{enumerate} The resulting handlebody $\mathcal{V}$ has
    boundary $\Sigma_g$, and the components of
    $\partial S$ bound pairwise disjoint properly
    embedded disks in $\mathcal{V}$. We denote by $\mathcal{W}$ the subhandlebody of $\mathcal{V}$ whose boundary is $\widehat{S}$. 

Now let $f \in \ker(\kappa)$. By the definition of $\kappa$, extending a representative of $f$ by the identity over the capping disks gives a homeomorphism of $\widehat{S}$ that is isotopic to the
identity. By the argument in the proof of
\cite[Lemma 3.3]{Hensel}, this homeomorphism extends to
a homeomorphism $F$ of $\mathcal{W}$. Since $F$ fixes
the capping disks pointwise, we can extend $F$ by the
identity over the remaining handlebodies to obtain a
homeomorphism of $\mathcal{V}$ whose restriction to
$\Sigma_g$ represents $i(f)$. Thus, letting $\mathcal{H}$
be the handlebody group corresponding to $\mathcal{V}$,
we have $i(\ker(\kappa)) \subseteq \mathcal{H}$.
\end{proof}

In particular, Lemma \ref{lemma:capping} implies that
if $f \in \ker(\kappa)$ and $i(f) \in \Gamma$, then
$[i(f)] = 0$ in $C(\Gamma)$. We are now ready to
prove Proposition \ref{prop:supportoneholedtorus}. 
\begin{proof}[Proof of Proposition \ref{prop:supportoneholedtorus}]
    By Lemma \ref{lemma:supportgenusone}, it suffices
to consider $f \in \Gamma$ supported on a connected
subsurface $S$ of genus at most one. Let $i$ and
$\kappa$ be as in Lemma \ref{lemma:capping}, and
choose $\tilde{f} \in \operatorname{Mod}(S)$ such
that $i(\tilde{f})=f$.
    
    We first remark that if the genus of $S$ is zero, then $\operatorname{Mod}(\widehat{S}) \cong \operatorname{Mod}(S^2)=1$. In particular, $\tilde{f} \in \ker(\kappa)$, and so $f = i(\tilde{f})$ extends to a handlebody by Lemma \ref{lemma:capping}. Thus $[f]=0$ in $C(\Gamma)$.

Now suppose that $S$ has genus one. If $S$ is
a one-holed torus, there is nothing to prove.
Otherwise, we can choose a one-holed torus
$T \subseteq S$ such that $\overline{S \setminus T}$
is a sphere with boundary. Our goal is to replace $\tilde{f}$ with a mapping class supported on $T$ without changing its image
under $\kappa$.

We first observe that the composition
$$\operatorname{Mod}(T) \longrightarrow
\operatorname{Mod}(S) \xlongrightarrow{\kappa}
\operatorname{Mod}(\widehat{S})$$
is surjective. Indeed, since $\widehat{S}$ is a
closed torus, its mapping class group is generated
by Dehn twists about two curves that intersect once,
and we can choose these curves to lie in $T$.
It follows that we can choose $t \in \operatorname{Mod}(S)$
supported on $T$ such that
$\kappa(t) = \kappa(\tilde{f})$.

Since $\Gamma$ is finite-index in $\operatorname{Mod}(\Sigma_g)$, there exists $n \geq 1$
such that $i(t)^n \in \Gamma$. Moreover, we have
$$\kappa(\tilde{f}^n t^{-n})
= \kappa(\tilde{f})^n \kappa(t)^{-n} = 1.$$
Thus, by Lemma \ref{lemma:capping},
$f^n i(t)^{-n}$ belongs to some handlebody group
$\mathcal{H} \in \mathscr{H}$. Since
$f^n i(t)^{-n} \in \Gamma \cap \mathcal{H}$, we have
$$0 = [f^n i(t)^{-n}]
= n[f] - [i(t)^n]$$
in $C(\Gamma)$. Thus
$$[f] = \frac{1}{n}[i(t)^n],$$
where $i(t)^n \in \Gamma$ is supported on a
one-holed torus. Our result follows.
\end{proof}

\section{Conjugation actions on the cokernel} \label{section:actionsoncokernel}  

In this section, we use conjugation actions on
$C(\Gamma)$ to show that the spanning set obtained
in Proposition \ref{prop:supportoneholedtorus}
consists entirely of zero classes. We begin by
reducing to the case where $\Gamma$ is normal.

\begin{lemma} \label{lemma:normal}
    To show that $C(\Gamma)=0$ for every finite-index subgroup $\Gamma < \operatorname{Mod}(\Sigma_g)$, it suffices to consider finite-index normal subgroups of $\operatorname{Mod}(\Sigma_g)$.
\end{lemma}

\begin{proof}
    Assume that $C(\tilde{N}) = 0$ for all finite-index normal subgroups $\tilde{N} < \operatorname{Mod}(\Sigma_g)$, and let $\Gamma < \operatorname{Mod}(\Sigma_g)$ be an arbitrary finite-index subgroup. We will show that $C(\Gamma)=0$. Let $$N := \bigcap_{f \in \operatorname{Mod}(\Sigma_g)} f \Gamma f^{-1}$$ be the normal core of $\Gamma$. Then $N$ is a finite-index normal subgroup\footnote{This follows from the fact that $N$ is the kernel of the action of $\operatorname{Mod}(\Sigma_g)$ on the finite set of left cosets $\operatorname{Mod}(\Sigma_g) / \Gamma$ by left multiplication. See \cite[Section 4.2, Theorem 3]{DF}.} of $\operatorname{Mod}(\Sigma_g)$, so $C(N) = 0$. The group $N$ is also finite-index in $\Gamma$, and so the map $$i_*: H_1(N;\Q) \longrightarrow H_1(\Gamma; \Q)$$ induced by the injection is surjective. See \cite[Proposition III.9.5]{Brown} and \cite[Lemma 3.2]{HoldenAbelianizations}. Since $N \cap \mathcal{H} \subset \Gamma \cap \mathcal{H}$ for all handlebody groups $\mathcal{H} \in \mathscr{H}$, we have $$i_*(\operatorname{im}(\eta_N)) \subset \operatorname{im}(\eta_{\Gamma}).$$ It follows that we have a surjection $$C(N) \longrightarrow C(\Gamma).$$ Since we are assuming that $C(N)=0$, we have $C(\Gamma)=0$ as desired.
\end{proof}

For the remainder of this section, assume that
$\Gamma$ is a finite-index normal subgroup of
$\operatorname{Mod}(\Sigma_g)$. The conjugation
action of $\operatorname{Mod}(\Sigma_g)$ on $\Gamma$
induces an action on $H_1(\Gamma;\Q)$. We first
observe that this action descends to $C(\Gamma)$.

Since the handlebody subgroups of
$\operatorname{Mod}(\Sigma_g)$ form a single
conjugacy class (see \cite[Section 3]{Hensel}),
$\operatorname{Mod}(\Sigma_g)$ acts on $\mathscr{H}$
by conjugation. Moreover, for each
$\mathcal{H} \in \mathscr{H}$ and
$f \in \operatorname{Mod}(\Sigma_g)$, we have
$$f(\Gamma \cap \mathcal{H})f^{-1}
= \Gamma \cap (f\mathcal{H}f^{-1}).$$
Thus, conjugation by $f$ induces an isomorphism
$$H_1(\Gamma \cap \mathcal{H};\Q)
\longrightarrow
H_1(\Gamma \cap (f\mathcal{H}f^{-1});\Q).$$
These isomorphisms define an action of
$\operatorname{Mod}(\Sigma_g)$ on the domain of
$\eta_\Gamma$ with respect to which $\eta_\Gamma$
is equivariant. In particular,
$\operatorname{im}(\eta_\Gamma)$ is invariant under
the conjugation action, so this action descends
to $C(\Gamma)$.

For a subgroup $G < \operatorname{Mod}(\Sigma_g)$,
define
$$W(G,\Gamma) :=
\operatorname{im}(H_1(\Gamma \cap G;\Q)
\longrightarrow C(\Gamma)).$$
Since $\Gamma \cap G$ is normal in $G$, the
conjugation action of $G$ on $C(\Gamma)$ preserves
$W(G,\Gamma)$. This construction is inspired by Step 4 of \cite[Lemma 3.2]{PutmanWieland}.

By Proposition \ref{prop:supportoneholedtorus},
it suffices to show that $W(G,\Gamma)=0$ whenever
$G$ is the image of the mapping class group of a
one-holed torus under the homomorphism induced by
inclusion. The following lemma, inspired by the
proof of \cite[Theorem 3.3]{PutmanWieland}, gives
a criterion for the vanishing of $W(G,\Gamma)$.

\begin{lemma} \label{lemma:trivialaction}
    Suppose that $\Gamma < \operatorname{Mod}(\Sigma_g)$ is a finite-index normal subgroup and that $G < \operatorname{Mod}(\Sigma_g)$ is generated by Dehn twists. If the conjugation action of $G$ on $W(G, \Gamma)$ is trivial, then $W(G,\Gamma)=0$.
\end{lemma}

\begin{proof}
    Let $\Delta := \Gamma \cap G$. Since $\Delta$ is a finite-index normal subgroup of $G$, we have the exact sequence $$1 \longrightarrow \Delta \longrightarrow G \longrightarrow G / \Delta \longrightarrow 1.$$ The associated five-term exact sequence contains the exact sequence $$H_2(G/ \Delta; \Q) \longrightarrow H_1(\Delta; \Q)_G \longrightarrow H_1(G; \Q) \longrightarrow H_1(G/ \Delta; \Q) \longrightarrow 0.$$ Since $G / \Delta$ is finite, $H_i(G/ \Delta; \Q) = 0$ for $i \in \{1,2\}$. Thus the inclusion $\Delta \hookrightarrow G$ induces an isomorphism \begin{equation} \label{eq:coinvariantsisom} H_1(\Delta; \Q)_G \cong H_1(G;\Q). \end{equation} Now, by definition, we have a $G$-equivariant surjection $$H_1(\Delta; \Q) \longrightarrow W(G,\Gamma).$$ Passing to coinvariants is right exact, so we have a surjection $$H_1(\Delta; \Q)_G \longrightarrow W(G,\Gamma)_G.$$ By assumption, $G$ acts trivially on $W(G,\Gamma)$, so $W(G,\Gamma)_G = W(G,\Gamma)$. Thus we have a surjection $$H_1(\Delta; \Q)_G \longrightarrow W(G,\Gamma).$$ It therefore suffices to show that a spanning set
    for $H_1(\Delta; \Q)_G$ maps to zero in $W(G, \Gamma)$.

    Let $\mathscr{T}$ be a generating set for $G$ consisting of Dehn twists. For each $T_c \in \mathscr{T}$, choose $k_c \geq 1$ such that $T_c^{k_c} \in \Delta$. Since $H_1(G;\Q)$ is
    spanned by the classes $[T_c]$ for $T_c \in \mathscr{T}$, and since the isomorphism in Equation \ref{eq:coinvariantsisom} sends
    $[T_c^{k_c}]$ to $k_c[T_c]$, we conclude that $H_1(\Delta;\Q)_G$ is spanned by the classes $[T_c^{k_c}]$ for $T_c \in \mathscr{T}$. Since every Dehn twist extends over some handlebody (see \cite[Lemma 5.7]{Hensel}), each of these classes maps to zero in $W(G,\Gamma)$. It follows that $W(G,\Gamma) =0$.
\end{proof}

By Lemma \ref{lemma:trivialaction}, in order to show that $W(G,\Gamma)=0$ for a subgroup $G$ generated by Dehn twists, it suffices to show that $G$ acts trivially on $W(G,\Gamma)$. We establish this for subgroups supported on one-holed tori using an interval bundle construction as described in \cite[Example 5.8]{Hensel}.

\begin{lemma} \label{lemma:doubling}
    Let $g \geq 2$ and let $\Gamma < \operatorname{Mod}(\Sigma_g)$
    be a finite-index normal subgroup. Let $S \subseteq
    \Sigma_g$ be a one-holed torus, and let $G$ denote
    the image of $\operatorname{Mod}(S)$ in
    $\operatorname{Mod}(\Sigma_g)$ under the homomorphism induced
    by inclusion. Then the conjugation action of $G$ on
    $W(G,\Gamma)$ is trivial.
\end{lemma}

\begin{proof} The idea is to show that for each $f \in \Gamma \cap G$, the class $[f] \in W(G,\Gamma)$ is a rational multiple
of the class of a mapping class supported on a
one-holed torus disjoint from $S$. Since such a
mapping class commutes with every element of $G$,
the desired result will follow.

We use the interval bundle construction described in
\cite[Example 5.8]{Hensel}. Consider the genus-two
handlebody $\mathcal{V}_2 := S \times [0,1]$, whose boundary is
given by
$$\partial \mathcal{V}_2 = (S \times \{0\}) \cup
(\partial S \times [0,1]) \cup (S \times \{1\}).$$
The two copies of $S$ are joined by the annulus
$\partial S \times [0,1]$. By attaching $g-2$ handles
to $\mathcal{V}_2$ along disks contained in the interior of this
annulus, we obtain a genus-$g$ handlebody $\mathcal{V}_g$, as
depicted in Figure \ref{fig:intervalbundle}.

\begin{figure}[H]
    \centering
    \includegraphics[scale=.6]{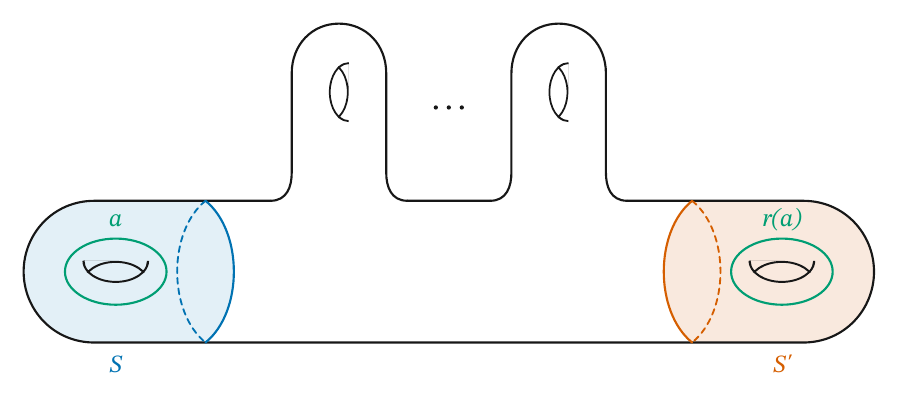}
    \caption{The genus-$g$ handlebody obtained by
attaching $g-2$ handles to $S \times [0,1]$.
The one-holed tori $S$ and $S'$ correspond to
$S \times \{0\}$ and $S \times \{1\}$,
respectively.}
    \label{fig:intervalbundle}
\end{figure}

We identify $\partial \mathcal{V}_g$ with $\Sigma_g$ so that $S \times \{0\}$ is identified with the original
    subsurface $S \subseteq \Sigma_g$. Let $S'$ denote
    the subsurface of $\Sigma_g$ corresponding to
    $S \times \{1\}$. In particular, $S$ and $S'$ are
    disjoint one-holed tori. The identification
    $$(x,0) \longmapsto (x,1)$$
    induces a homeomorphism $r: S \longrightarrow S'$.
    Since the two copies of $S$ inherit opposite
    orientations from $\partial \mathcal{V}_g$, the homeomorphism
    $r$ is orientation-reversing.

Now let $f \in \Gamma \cap G$, and choose a homeomorphism
$F:S \longrightarrow S$ fixing $\partial S$ pointwise
whose extension by the identity to $\Sigma_g$
represents $f$. The homeomorphism
$$F \times \operatorname{id}:
\mathcal{V}_2 \longrightarrow \mathcal{V}_2$$
restricts to the identity on $\partial S \times [0,1]$,
and hence extends by the identity over the additional
handles to a homeomorphism
$$\widetilde{F}:\mathcal{V}_g \longrightarrow
\mathcal{V}_g.$$

Under our identification of $\partial\mathcal{V}_g$
with $\Sigma_g$, the homeomorphism $\widetilde{F}$
restricts to $F$ on $S$ and to the identity outside
of $S \cup S'$. To determine its restriction to $S'$,
recall that $r:S \longrightarrow S'$ identifies
$(x,0)$ with $(x,1)$. For each $x \in S$, we have
$$\widetilde{F}(x,1) = (F(x),1).$$
Under our identification, this says precisely that
$$\widetilde{F}(r(x)) = r(F(x)).$$
Thus, $\widetilde{F}|_{S'} = rFr^{-1}$.

Let $f'$ denote the mapping class of $\Sigma_g$
obtained by extending $rFr^{-1}$ by the identity
outside of $S'$. Since $S$ and $S'$ are disjoint,
the restriction of $\widetilde{F}$ to
$\partial\mathcal{V}_g$ represents $ff'$.
Thus, letting $\mathcal{H}$ denote the handlebody
group corresponding to the filling $\mathcal{V}_g$,
we have
\begin{equation} \label{eq:ffprime}
    ff' \in \mathcal{H}.
\end{equation}

    Since $\Gamma$ is finite-index in $\operatorname{Mod}(\Sigma_g)$,
    there exists $k \geq 1$ such that $(f')^k \in \Gamma$.
    Moreover, since $f$ and $f'$ have disjoint supports,
    they commute, and so
    $$(ff')^k = f^k(f')^k \in \Gamma \cap \mathcal{H}.$$
    It follows that
    $$0 = [(ff')^k] = k[f] + [(f')^k]$$
    in $C(\Gamma)$, and hence
    $$[f] = -\frac{1}{k}[(f')^k].$$

    Now let $h \in G$. Since $h$ and $f'$ are supported
    on disjoint subsurfaces, they commute. Thus
    \begin{align*}
        h \cdot [f]
        &= -\frac{1}{k} h \cdot [(f')^k] \\
        &= -\frac{1}{k}[h(f')^kh^{-1}] \\
        &= -\frac{1}{k}[(f')^k] \\
        &= [f].
    \end{align*}
    Since $W(G,\Gamma)$ is spanned by the classes $[f]$
    for $f \in \Gamma \cap G$, it follows that the
    conjugation action of $G$ on $W(G,\Gamma)$ is trivial.
\end{proof}

\begin{example}[Annulus twists] 
    We illustrate the construction in the proof of
    Lemma \ref{lemma:doubling} in the case where $f$ is
    a Dehn twist. Let $a$ be an essential simple closed
    curve in the interior of $S$, as depicted in
    Figure \ref{fig:intervalbundle}. Since
    $r:S\longrightarrow S'$ is orientation-reversing,
    we have
    $$rT_ar^{-1} = T_{r(a)}^{-1}.$$
    Applying the construction above to $T_a$, we obtain
    $$T_a(rT_ar^{-1}) = T_aT_{r(a)}^{-1}
    \in \mathcal{H},$$
    where $\mathcal{H}$ is the handlebody group
    corresponding to the filling $\mathcal{V}_g$.

    Note that $a \times [0,1]$ is a properly embedded annulus in $\mathcal{V}_2 \subseteq \mathcal{V}_g$ whose boundary components correspond to $a$ and $r(a)$. Thus $T_aT_{r(a)}^{-1}$ is an annulus twist, and we recover the familiar fact that annulus twists
    extend over handlebodies. The interval bundle construction above generalizes this to arbitrary mapping classes supported on $S$. 

\end{example}

\section{Proof of Theorem \ref{maintheorem:surjectivemarked}}

We are now ready to prove Theorem \ref{maintheorem:surjectivemarked}.

\begin{proof}[Proof of Theorem \ref{maintheorem:surjectivemarked}]
    By Proposition \ref{prop:forgetfulcokernel},
    it suffices to consider the case where $p=b=0$. By Lemma \ref{lemma:normal}, we may further assume that $\Gamma$ is normal in $\operatorname{Mod}(\Sigma_g)$.
    For each one-holed torus $S \subseteq \Sigma_g$,
    let $G_S$ denote the image of $\operatorname{Mod}(S)$
    under the homomorphism induced by inclusion.
    By Proposition \ref{prop:supportoneholedtorus}, we have
    $$C(\Gamma) = \sum_S W(G_S,\Gamma),$$
    where the sum is taken over all one-holed tori in
    $\Sigma_g$.

    By Lemma \ref{lemma:doubling}, the conjugation action
    of $G_S$ on $W(G_S,\Gamma)$ is trivial. Since $G_S$
    is generated by Dehn twists, it follows from
    Lemma \ref{lemma:trivialaction} that
    $W(G_S,\Gamma)=0$. Thus $C(\Gamma)=0$, completing
    the proof.
\end{proof}

\end{document}